\documentclass[11pt]{article}
\usepackage[T1]{fontenc}
\usepackage[utf8]{inputenc}
\usepackage{lmodern}
\usepackage{amsmath,amsfonts,amssymb,amsthm}
\usepackage{graphicx}
\usepackage{natbib}
\usepackage{algorithm}
\usepackage{algorithmic}

\usepackage[a4paper,top=2.5cm,bottom=2.5cm,left=2.5cm,right=2.5cm]{geometry}
\usepackage[table]{xcolor}
\usepackage[colorlinks=true, allcolors=blue]{hyperref}
\usepackage{caption}
\usepackage[justification=centering]{subcaption}

\usepackage{booktabs}
\usepackage{xspace}

\usepackage{authblk}

\usepackage{todonotes}

\usepackage{mathtools}

\usepackage{enumitem}
\setlist[itemize,3]{label=$\diamond$}

\title{Efficient Implementation of SDP Cuts in RLT-Based Global Optimization} 
\author[1]{Marta Ceán-Romero}
\author[2,3]{Julio González-Díaz}
\author[3,4]{Brais González-Rodríguez\thanks{Corresponding author: brais.gonzalez.rodriguez@uvigo.gal}}
\affil[1]{Faculty of Mathematics, University of Santiago de Compostela, 15782 Santiago de Compostela, Spain}
\affil[2]{Department of Statistics, Mathematical Analysis and Optimization and MODESTYA Research Group, University of Santiago de Compostela, 15782 Santiago de Compostela, Spain}
\affil[3]{CITMAga (Galician Center for Mathematical Research and Technology), 15782 Santiago de Compostela, Spain}
\affil[4]{Department of Statistics and Operational Research and SiDOR Research Group, University of Vigo, 32004 Ourense, Spain}

\date{\today}

\begin{document}

\maketitle


\medskip

\begin{abstract}
The Reformulation-Linearization Technique (RLT) is a well-established framework for solving polynomial optimization problems using linear relaxations within spatial branch-and-bound algorithms. 
Although linear semidefinite programming (SDP) cuts have been proposed to tighten RLT relaxations at a modest computational cost, previous studies have delivered mixed results, showing that these cuts  can even degrade solver performance. We identify the structural cause of this behavior: the introduction of diagonal RLT variables $X_{ii}$ absent from the original relaxations, together with their associated bound-factor constraints. In sparse problems, the proliferation of these spurious variables may increase both the solution times of the relaxations and the size of the search tree. In light of recent results on sparse positive semidefinite cuts, this reveals an intrinsic trade-off: diagonal variables strengthen the cuts, but the improvement may be outweighed by their computational overhead. To overcome this limitation, we propose a refined approach that restricts the construction of moment matrices to variables whose quadratic terms already appear in the base relaxation. Through a comprehensive computational study on continuous and mixed-integer benchmarks using the global solver RAPOSa, we show that the resulting refined SDP cuts consistently improve solver performance in terms of solved instances, running times, and optimality gaps. Finally, we show that the same refinement principle can be successfully applied to (nonlinear) SOCP and SDP tightenings of the linear RLT relaxations.
\end{abstract}

\section{Introduction}
\label{sec:introduction}

The design and implementation of global optimization algorithms for nonconvex mixed-integer nonlinear programming (MINLP) problems, and in particular for polynomial optimization problems, has experienced substantial progress over the past decades \citep{Belotti2013,Burer2012}. Polynomial optimization encompasses a wide range of classical formulations in operations research and engineering, including linear, mixed-integer linear, and nonconvex quadratic programming, with applications ranging from the design of wastewater treatment systems and of water networks \citep{Castro2007,Teles2012} to optimal power flow in power systems \citep{Ghaddar2016}. Because these problems are generally NP-hard and exhibit multiple local optima, state-of-the-art global solvers typically rely on spatial branch-and-bound schemes in which valid convex or polyhedral relaxations are solved at each node of the search tree. Examples include ANTIGONE \citep{MisenerFloudas2014}, BARON \citep{TawarmalaniSahinidis2005,Khajavirad2018,Sahinidis2024}, Couenne \citep{Belotti2009}, SCIP \citep{Bestuzheva2023}, and commercial solvers such as Gurobi \citep{Gurobi} and Xpress \citep{FICO2024}.

The Reformulation-Linearization Technique (RLT) plays a central role among the techniques developed to construct such relaxations. Originally introduced by \citet{SheraliAdams1990,SheraliAdams1999} to generate hierarchies of relaxations for zero-one and mixed-discrete problems, RLT was adapted to continuous nonconvex polynomial programming problems by \citet{Sherali1992}. In this framework, valid polynomial inequalities, referred to as bound-factor constraints, are generated from products of variable bound factors, and every nonlinear monomial is subsequently replaced by an auxiliary RLT variable to yield a linear programming (LP) relaxation. Embedding these LP relaxations within a spatial branch-and-bound algorithm guarantees convergence to a global optimum \citep{Sherali1992}. Over the years, numerous enhancements have been proposed to strengthen or streamline RLT-based schemes, including convexification cuts \citep{Sherali1995,Audet2000}, tighter bound-factor constructions \citep{Sherali1997}, reduced representations exploiting linear equalities \citep{Sherali2012Reduced}, and multilinear polytope cuts \citep{DelPia2020}.

A fundamental challenge in the practical implementation of RLT is the combinatorial growth of the relaxations, since both the number of auxiliary RLT variables and the number of bound-factor constraints grow exponentially with the number of variables and the degree of the problem. To address this bottleneck, \citet{Dalkiran2013} proved that global convergence is preserved if bound-factor constraints are generated exclusively for a reduced subset of monomials called $J$-sets, defined as the maximal monomials (with respect to multiset inclusion) present in the original polynomial problem. In sparse problems, where only a small fraction of all possible monomials appear, the $J$-set filtering dramatically reduces the number of RLT variables and constraints, yielding smaller and faster-to-solve LP relaxations, which more than compensate the loss in tightness. This filtering strategy forms the backbone of modern RLT-based global solvers such as RLT-POS \citep{Dalkiran2016} and RAPOSa \citep{GonzalezRodriguez2023}, and has recently been combined with machine learning techniques for spatial branching \citep{Ghaddar2023}, domain reduction enhancements \citep{GomezCasares2026}, and mixed-integer extensions \citep{GonzalezDiaz2026}.

In parallel with polyhedral RLT relaxations, conic optimization models and, most notably, Semidefinite Programming (SDP) and Second-Order Cone Programming (SOCP), have become a cornerstone for tightening relaxations of nonconvex quadratic and polynomial problems \citep{Shor1987,Anstreicher2009,Boyd2004}. While hierarchies of moment and sum-of-squares SDP relaxations \citep{Lasserre2001,Parrilo2003,Waki2008} provide strong theoretical guarantees, their rapid dimensional growth limits their direct application within general-purpose branch-and-bound solvers. Nevertheless, first-order SDP and SOCP relaxations have proven highly effective when combined with RLT constraints in branch-and-bound algorithms for nonconvex quadratic programming \citep{Burer2008,Anstreicher2009,Buchheim2013,Bonami2018,Elloumi2019}. 
More recently, \citet{GonzalezRodriguez2025} integrated nonlinear SOCP and SDP tightening constraints directly into the RLT relaxations of RAPOSa for general polynomial problems, with the conic formulations delivering the best performance in roughly half of the tested instances, albeit at the price of substantially higher node and overall solution times in some instances for which the conic approach did not pay off.

To harness the tightness of semidefinite relaxations without incurring the computational cost of solving nonlinear conic subproblems at every node of the branch-and-bound tree, \citet{Sherali2012} proposed tightening RLT linear relaxations via linear SDP-based cutting planes (hereafter \emph{SDP cuts}). Given a vector of monomials $\omega$, matrix $M = \omega\omega^T$ is positive semidefinite at any feasible solution of the original problem. By evaluating the linearized matrix $M^L = [\omega\omega^T]_L$ at the optimal solution of a node relaxation and computing the eigenvectors associated with its negative eigenvalues, valid linear cuts of the form $\alpha^T M^L \alpha \ge 0$ can be added to separate the current relaxation solution \citep{Sherali2012,BalteanLugojan2018}.

Linear outer approximations of the positive semidefinite (PSD) cone have also been studied beyond the RLT literature, where a central concern has been to keep the resulting cuts sparse, so that the node relaxations remain cheap to solve \citep{SheraliFraticelli2002,Qualizza2012,BalteanLugojan2018,Dey2022,Blekherman2022}. Most notably, \citet{Gunluk2026} have recently developed a theoretical framework, based on the conic duality between the cone of PSD-completable partial matrices and the cone of PSD matrices with a prescribed sparsity pattern, to construct sparse SDP cuts for nonconvex quadratically constrained quadratic programs (QCQPs). Their cuts are supported only on the entries of the lifted matrix $Y = \begin{psmallmatrix} 1 & x^{T} \\ x & X \end{psmallmatrix}$ that belong to the aggregate sparsity pattern of the problem, and they prove that the resulting linear relaxation attains the same bound as the full SDP (Shor) relaxation, with finitely many cuts sufficing under standard regularity conditions. Computationally, adding these cuts substantially improves the performance of Gurobi's spatial branch-and-bound on sparse box-constrained QCQPs and on several groups of QPLIB instances. Importantly for our purposes, a structural requirement for the sparsity patterns in \citet{Gunluk2026} is that they contain the diagonal of $X$: diagonal lifted variables $X_{ii} = x_i^2$ are part of their formulation, regardless of whether the term $x_i^2$ appears in the problem, either alone or as part of a larger monomial. This is not an arbitrary modeling choice, but an intrinsic feature of SDP cuts. 
Thus, $X_{ii}$ variables are key to the tightness of the SDP cuts but, as we show in this paper, when the corresponding $x_i^2$ monomials are not present in the original formulation they can also entail an important computational overhead.

Despite the solid theoretical motivation behind SDP cuts, their practical behavior inside state-of-the-art RLT solvers has been mixed. In the computational study of RAPOSa reported in \citet{GonzalezRodriguez2023}, adding SDP cuts to a bare-bones RLT baseline delivered clear improvements in optimality gaps and node counts. However, when SDP cuts were combined with the full suite of enhancements in RAPOSa—including $J$-sets and bound tightening—they significantly degraded overall performance, particularly on sparse instances from MINLPLib \citep[see Section~5.7 in][]{GonzalezRodriguez2023}. As a consequence, SDP cuts were disabled in the default configuration of RAPOSa, and understanding the root cause of this performance drop was left as an open question for future research.

In this paper, we resolve this question by identifying the structural mechanism behind the performance degradation of standard SDP cuts and proposing an effective algorithmic solution. When constructing $M^L = [\omega\omega^T]_L$ from the variables appearing in a $J$-set, the off-diagonal entries $X_{ij}$, with $i \ne j$, correspond to submonomials of the $J$-set and are therefore guaranteed to be present in the base relaxation. By contrast, the diagonal entries require the pure quadratic RLT variables $X_{ii} = [x_i^2]_L$. As noted in \citet{GonzalezRodriguez2023}, whenever these univariate quadratic terms do not appear in the original problem, the missing RLT variables $X_{ii}$ must be added, along with their associated bound-factor constraints. This is relevant when solving practical problems, for which bilinear products are common but $x_i^2$ terms are often scarce or entirely absent. Thus, the above procedure may introduce a large number of what we call \emph{spurious RLT variables}, inflating the size of the LP relaxations and counteracting the sparsity benefits of the $J$-set approach. This is consistent with the numerical results reported in \citet{Gunluk2026}, which show that their procedure for generating sparse SDP cuts is significantly more effective on dense instances than on sparse ones. The latter are precisely the instances for which spurious variables are needed to construct the cuts.

To overcome this issue, we introduce a simple sparsity-preserving \emph{refined} strategy for the generation of the SDP cuts. When constructing a generating vector $\omega$, we exclude variables for which the monomial $x_i^2$ is not present in any monomial of the original problem. This ensures that all resulting SDP cuts are expressed entirely in terms of existing RLT variables, requiring zero additional variables and zero additional bound-factor constraints. Furthermore, we show that the same phenomenon of spurious diagonal variables affects (nonlinear) SOCP and SDP conic tightenings \citep{GonzalezRodriguez2025}, and that applying our refinement strategy to these tightenings reduces running times and optimality gaps compared with their standard counterparts.

Our findings complement those of \citet{Gunluk2026} by examining the other side of the trade-off involved in adding SDP cuts to sparse relaxations. Diagonal terms can be essential for fully exploiting the tightness of the positive semidefinite cone. Indeed, \citet{Gunluk2026} retain the full diagonal of \(Y\) while avoiding dense eigenvector cuts. They show that sparse SDP cuts can deliver the SDP bound with linear relaxations that are cheaper to solve than those obtained with dense SDP cuts. We focus instead on the cost of the diagonal entries themselves and show that, in RLT-based branch-and-bound with \(J\)-sets, when these entries are not native to the original relaxation, the overhead of introducing them outweighs the additional tightness they provide. Our experiments show that excluding spurious diagonal terms consistently reduces running times and optimality gaps, particularly on sparse instances, where pure quadratic terms are scarce. The impact of the diagonal terms is amplified by the different ways the cuts are used: \citet{Gunluk2026} generate them before branching by solving the SDP relaxation and a sequence of separation SDPs, then pass the strengthened formulation to Gurobi. In RAPOSa, SDP cuts are separated at every node through eigenvalue decompositions and inherited along the tree, so the spurious variables and their bound-factor constraints persist throughout the branch-and-bound tree.

The main contributions of this work can be summarized as follows:
\begin{itemize}
    \item \textbf{Diagnosis of the spurious variable bottleneck:} We analyze the interaction between moment matrix construction and $J$-set sparsity filtering, demonstrating through an isolated computational experiment (\texttt{AddVars}) that the introduction of spurious diagonal RLT variables $X_{ii}$ and their associated bound-factor constraints is the primary driver of the performance degradation observed in standard SDP cuts. This tension between tightness and relaxation size is intrinsic to linear SDP cuts, since no $M^L$ matrix can involve an original variable $x_i$ or a bilinear term $X_{ij}$ without involving $X_{ii}$.
    \item \textbf{Refined SDP cuts:} We propose a vector selection rule that generates valid linear SDP cuts without introducing any additional RLT variables or bound-factor constraints into the node relaxations.
    \item \textbf{Computational validation on continuous and mixed-integer problems:} Using RAPOSa \citep{GonzalezRodriguez2023,GonzalezDiaz2026}, we evaluate the proposed approach on six benchmark sets extracted from DS \citep{Dalkiran2016}, BoxQP-spar \citep{VandenbusscheNemhauser2005,BurerVandenbussche2009,Burer2010}, MINLPLib \citep{Bussieck2003}, and QPLIB \citep{Furini2019}, covering both continuous and mixed-integer polynomial optimization problems. Our results show that the refined SDP cuts eliminate the degradation on sparse instances while preserving the strong tightening on dense problems, consistently outperforming both the baseline configuration and standard SDP cuts in running time and optimality gap.
    \item \textbf{Extension to nonlinear conic tightenings:} We extend the refined strategy to nonlinear SOCP and SDP tightenings, showing that it reduces the per-node solution time, the running time and the optimality gap of the conic tightenings in every test set and for every conic configuration considered.
\end{itemize}

The remainder of this paper is organized as follows. Section~\ref{sec:rlt_sdp_framework} reviews the classical RLT framework, the $J$-set filtering strategy, and the generation of linear SDP cuts. Section~\ref{sec:spurious_variables_diagnosis} analyzes the emergence of spurious diagonal variables in sparse formulations. Section~\ref{sec:refined_sdp_cuts} describes the refined SDP-cuts strategy 
and its integration into RAPOSa. Section~\ref{sec:computational_experience} reports the computational results for the isolated \texttt{AddVars} experiment and the refined SDP cuts across continuous and mixed-integer benchmarks. Section~\ref{sec:conic_generalization} extends the refined framework to nonlinear SOCP and SDP tightenings. Finally, Section~\ref{sec:conclusions} concludes and discusses directions for future research.

\section{RLT and semidefinite cuts}
\label{sec:rlt_sdp_framework}

In this section, we briefly review the foundations of the Reformulation-Linearization Technique (RLT) for polynomial optimization problems, the $J$-set approach used to preserve sparsity, and the classical procedure for generating linear SDP-based cuts.

\subsection{Polynomial optimization and the classical RLT scheme}
\label{subsec:rlt_foundations}

Following \citet{Sherali1992}, consider a polynomial optimization problem defined as:

\begin{equation}
\begin{aligned}
\text{minimize} & \quad \phi_0(x)\\
\text{subject to}  & \quad \phi_r(x)\geq \beta_r, & r=1,2,\ldots, R_1, \\
& \quad \phi_r(x)=\beta_r, & r=R_1+1,\ldots,R,\\
& \quad x\in\Omega \subset \mathbb{R}^{n}\text{,}
\end{aligned}
\label{eq:PO}
\tag*{$PP(\Omega)$}
\end{equation}
where $N = \{1, \dots, n\}$ denotes the set of variable indices, and $\Omega = \{ x \in \mathbb{R}^{n} : 0 \le l_{j} \le x_{j} \le u_{j},\, l_j < u_j,\, \forall j \in N \}$ is a bounded hyperrectangle containing the feasible region.\footnote{As is standard in the RLT literature, the nonnegativity assumption $l_j \ge 0$ is made without loss of generality, as any variable with a negative lower bound can be shifted via a linear change of variables.} Each $\phi_{r}(x)$, for $r \in \{0, \dots, R\}$, is a multivariate polynomial of degree $\delta_{r} \in \mathbb{N}$ expressed as
\begin{equation}
\phi_{r}(x) = \sum_{t \in T_{r}} \alpha_{rt} \prod_{j \in J_{rt}} x_{j},
\end{equation}
where $T_{r}$ indexes the monomials in $\phi_r(x)$, $\alpha_{rt} \in \mathbb{R}$ are the corresponding real coefficients, and each $J_{rt}$ is a multiset of indices from $N$ containing the multiplicity of each variable in the monomial, with cardinality $|J_{rt}| \le \delta_{r}$. The degree of problem $PP(\Omega)$ is $\delta = \max_{r \in \{0, \dots, R\}} \delta_{r}$, and we denote by $(N, \delta)$ the collection of all multisets of indices from $N$ of cardinality $\delta$.

The Reformulation-Linearization Technique embeds linear relaxations of $PP(\Omega)$ into a spatial branch-and-bound scheme. Constructing the linear relaxation $LP(\Omega)$ at a given node involves two steps:
\begin{enumerate}
    \item \textbf{Reformulation:} Valid polynomial inequalities, called \emph{bound-factor constraints} (BFCs), are generated by taking products of the elementary variable bound factors $(x_{j} - l_{j}) \ge 0$ and $(u_{j} - x_{j}) \ge 0$. Specifically, for each pair of multisets $J_{1}$ and $J_{2}$ such that $J_{1} \cup J_{2} \in (N, \delta)$, the associated degree-$\delta$ bound-factor constraint is defined as
    \begin{equation}
    \label{eq:bfc}
    F_{\delta}(J_{1}, J_{2}) = \prod_{j \in J_{1}} (x_{j} - l_{j}) \prod_{j \in J_{2}} (u_{j} - x_{j}) \ge 0.
    \end{equation}
    
    \item \textbf{Linearization:} Problem $PP(\Omega)$ and the bound-factor constraints~\eqref{eq:bfc} are lifted into a higher-dimensional space by replacing each nonlinear monomial $\prod_{j \in J} x_{j}$ (with $2 \le |J| \le \delta$) with a corresponding continuous RLT variable:
    \begin{equation}
    \label{eq:rlt_var}
    X_{J} = \prod_{j \in J} x_{j}.
    \end{equation}
    For instance, the monomials $x_1 x_2 x_4$ and $x_1^2 x_3^2$ are replaced by the RLT variables $X_{124}$ and $X_{1133}$, respectively. Given a polynomial $\phi(x)$, we denote by $[\phi(x)]_{L}$ the linear expression resulting from replacing every monomial of degree greater than one in $\phi(x)$ with its associated RLT variable $X_{J}$.
\end{enumerate}

Combining these elements yields the classical RLT linear relaxation of $PP(\Omega)$:
\begin{equation}
\begin{aligned}
\text{minimize} & \quad [\phi_0(x)]_L & \\
\text{subject to}  & \quad [\phi_r(x)]_L \geq \beta_r, & r=1,2,\ldots, R_1, \\
& \quad [\phi_r(x)]_L =\beta_r, & r=R_1+1,\ldots,R,\\
& \quad [F_{\Omega}^{\delta}(J_1,J_2)]_L \geq 0, & \quad \forall J_{1} \cup J_{2} \in (N, \delta), \; |J_{1} \cup J_{2}| = \delta,\\
& \quad x\in\Omega \subset \mathbb{R}^{n}\text{.}\\
\end{aligned}
\label{eq:LP}
\tag*{$LP(\Omega)$}
\end{equation}
At each node of the branch-and-bound tree, the corresponding linear relaxation is solved. Whenever an optimal solution $(\bar{x}, \bar{X})$ of $LP(\Omega)$ satisfies all the RLT-defining identities~\eqref{eq:rlt_var}, $\bar{x}$ is feasible for $PP(\Omega)$ and provides a valid upper bound. Otherwise, each variable $j \in N$ is assigned a score $\theta_j$ measuring the violation of the identities~\eqref{eq:rlt_var} in which $j$ is involved, such as $\theta_{j} = \max_{J : 1 \le |J| \le \delta - 1} | \bar{X}_{J \cup \{j\}} - \bar{x}_{j} \bar{X}_{J} |$ in \citet{Sherali1992}, or weighted sums of violations as in \citet{GonzalezRodriguez2023} and \citet{Ghaddar2023}. The variable maximizing $\theta_j$ is selected for branching. Notice that when $PP(\Omega)$ also includes integer or binary variables, convergence to a global optimum is preserved by imposing integrality directly on the node relaxations, transforming $LP(\Omega)$ into a mixed-integer linear programming (MILP) relaxation handled by an auxiliary MILP solver \citep{GonzalezRodriguezThesis2022,GonzalezDiaz2026}.

\subsection{Sparsity filtering via \texorpdfstring{$J$}{J}-sets}
\label{subsec:jsets}

The number of RLT variables in the RLT formulation $LP(\Omega)$ is given by $\binom{n + \delta}{\delta} - (n + 1)$, while the number of bound-factor constraints is $\binom{2n + \delta - 1}{\delta}$ \citep{Sherali1992}. Both quantities grow exponentially with $n$ and $\delta$, quickly rendering the RLT relaxations intractable.

To mitigate this limitation and exploit the sparsity typical of real-world problems, \citet{Dalkiran2013} proved that it is not necessary to include all bound-factor constraints in $LP(\Omega)$ to guarantee convergence to a global optimum. Specifically, convergence is preserved if i)~one only includes the bound-factor constraints associated with the monomials that actually appear in $PP(\Omega)$, regardless of their degree and ii)~one removes the bound-factor constraints of any monomial $J'$ that is strictly contained in another monomial $J$.

Motivated by these theoretical results, \emph{$J$-sets} are defined as those monomials of degree greater than one present in $PP(\Omega)$ that are not contained in any other monomial of $PP(\Omega)$ \citep{Dalkiran2013}. In the $J$-set RLT relaxation, for each $J$-set $J$, one only adds the bound-factor constraints of degree $|J|$ obtained from pairs of multisets $J_1$ and $J_2$ with $J_{1} \cup J_{2}=J$:
\begin{equation}
\label{eq:jset_bfc}
\left[ \prod_{j \in J_{1}} (x_{j} - l_{j}) \prod_{j \in J_{2}} (u_{j} - x_{j}) \right]_{L} \ge 0, \quad \forall J_{1} \cup J_{2} = J.
\end{equation}
Crucially, restricting the bound-factor constraints to~\eqref{eq:jset_bfc} reduces not only the number of constraints in $LP(\Omega)$, but also the number of RLT variables: an RLT variable $X_{J'}$ is present in the relaxation if and only if $J' \subseteq J$ for some $J$-set $J$. As shown in \citet{Dalkiran2013} and \citet{GonzalezRodriguez2023}, adopting the $J$-set approach yields dramatic performance gains in non-dense instances and is essential for tackling medium and large problems.

In the sequel, the bound-factor constraints in the RLT relaxations $LP(\Omega)$ are assumed to have been generated using the $J$-set filtering strategy.

\subsection{Linear SDP-based cuts in RLT}
\label{subsec:sdp_cuts}
A crucial part of spatial branch-and-bound algorithms is the quality of their relaxations and, in particular, the dual bounds they provide. A well-known approach to tighten RLT relaxations consists in imposing positive semidefiniteness on lifted moment matrices \citep{Anstreicher2009,Sherali2012,GonzalezRodriguez2025}. Given a vector $\omega$ whose components are constants, original variables, or monomials of $PP(\Omega)$, matrix $M = \omega \omega^{T}$ satisfies $M \succeq 0$ at any feasible point $x \in \Omega$. Replacing each nonlinear entry of $M$ with the corresponding RLT variable yields the linearized matrix $M^{L} = [\omega \omega^{T}]_{L}$, and the linear matrix inequality $M^{L} \succeq 0$ defines a valid convex tightening of $LP(\Omega)$.

To avoid calling a specialized conic solver at every node of the branch-and-bound tree, \citet{Sherali2012} proposed approximating the condition $M^{L} \succeq 0$ through linear cutting planes, referred to as \emph{SDP cuts}. Let $(\bar{x}, \bar{X})$ be the optimal solution of the current relaxation $LP(\Omega)$, and let $\bar{M}_{L}$ denote the numerical matrix obtained by evaluating $M^{L}$ at $(\bar{x}, \bar{X})$. Whenever $\bar{M}_{L}$ has a negative eigenvalue $\lambda < 0$ with an associated eigenvector $\alpha \in \mathbb{R}^{|\omega|}$, the linear inequality
\begin{equation}
\label{eq:sdp_cut}
\alpha^{T} M^{L} \alpha \ge 0
\end{equation}
is a valid cut for $PP(\Omega)$ that strictly separates $(\bar{x}, \bar{X})$, since $\alpha^{T} \bar{M}_{L} \alpha = \lambda < 0$.

In \citet{Sherali2012} and \citet{GonzalezRodriguez2023}, three main choices are discussed for constructing the generating vector $\omega$ associated with a given $J$-set $J$:
\begin{itemize}
    \item $\omega^{1} = (x_{j})_{j \in J}$, containing the original variables appearing in $J$.
    \item $\omega^{2} = (1, (x_{j})_{j \in J})$, which appends the constant $1$ so that $M^{L}$ involves both original variables $x_j$ and second-order RLT variables $X_{ij}$, leading to tighter relaxations.
    \item $\omega^{3} = (1, (x_{j})_{j \in J}, \dots)$, which also incorporates higher-degree monomials provided that no product in $M$ exceeds the degree $\delta$ of $PP(\Omega)$.
\end{itemize}
Based on the computational analyses in \citet{Sherali2012} and \citet{GonzalezRodriguez2023}, RAPOSa builds $M^L$ from vector $\omega^{2}$ for each $J$-set~$J$.\footnote{In practical implementations, matrices $M^L$ of size greater than $10 \times 10$ are partitioned into $10 \times 10$ principal submatrices overlapping in 5 rows and columns (which reduces the cost of the eigenvalue decompositions and produces sparser cuts), although such matrices rarely appear in standard benchmarks. Then, a cut~\eqref{eq:sdp_cut} is added for each negative eigenvalue, and all generated cuts are inherited from each node to its descendants in the branch-and-bound tree.}

\section{Diagnosing the performance drop: spurious diagonal variables}
\label{sec:spurious_variables_diagnosis}

As mentioned in the introduction, \citet{GonzalezRodriguez2023} observed that although SDP cuts improved the performance of a basic RLT implementation, combining them with the rest of the enhancements in RAPOSa caused a substantial performance deterioration, especially on MINLPLib instances. In this section, we analyze the interaction between $J$-set sparsity filtering and the construction of $M^L$ to explain this behavior.

\subsection{Sparsity filtering and matrix construction}
\label{subsec:sparsity_conflict}

Anchoring the generation of SDP cuts to the $J$-sets of $PP(\Omega)$ is intended to preserve the sparsity of the $J$-set relaxation $LP(\Omega)$. Indeed, for a given $J$-set $J$, consider the linearized matrix $M^{L} = [\omega^{2}(\omega^{2})^{T}]_{L}$ generated by $\omega^{2} = (1, (x_{j})_{j \in J})^{T}$, whose entries are given by
\begin{equation}
M^{L}_{00} = 1, \quad M^{L}_{0j} = M^{L}_{j0} = x_{j},\, \forall j \in J, \quad M^{L}_{ij} = X_{ij}, \,\forall i \ne j \in J, \quad \text{and} \quad M^{L}_{ii} = X_{ii}, \, \forall i \in J.
\end{equation}

Let us examine which RLT variables in $M^L$ are guaranteed to belong to the $J$-set relaxation $LP(\Omega)$. Let $i,j\in J$, with $i\neq j$:
\begin{itemize}
    \item Given the off-diagonal entry $M^{L}_{ij} = X_{ij}$, the multiset $\{i, j\}$ is a submonomial of $J$, \emph{i.e.}, $\{i, j\} \subseteq J$. Consequently, when the bound-factor constraints~\eqref{eq:jset_bfc} associated with $J$ are expanded and linearized, the bilinear RLT variable $X_{ij}$ is \emph{always} present in $LP(\Omega)$.
    \item By contrast, for the diagonal entry $M^{L}_{ii} = X_{ii}$, the multiset $\{i, i\}$ belongs to the $J$-set relaxation $LP(\Omega)$ if and only if $\{i, i\} \subseteq J'$ for some $J$-set $J'$ of $PP(\Omega)$, that is, if and only if variable $x_i$ appears with degree at least two in at least one monomial of $PP(\Omega)$.
\end{itemize}

Whenever a variable $x_i$ does not appear with degree at least two in at least one monomial of $PP(\Omega)$, the quadratic RLT variable $X_{ii} = [x_i^2]_L$ does not exist in the $J$-set relaxation $LP(\Omega)$. We refer to any such diagonal RLT variable $X_{ii}$ as a \emph{spurious variable}.

As noted in \citet{GonzalezRodriguez2023}, if a spurious variable $X_{ii}$ appears in $M^L$, $X_{ii}$ needs to be explicitly incorporated into the linear relaxation in order to evaluate $\bar{M}^L$ and add cuts of the form $\alpha^{T} M^{L} \alpha \ge 0$. Moreover, for $X_{ii}$ to be bounded in the resulting relaxation it must be linked to the original variable $x_i$. To this end, the $J$-set $\{i, i\}$ must be added to the relaxation, which entails introducing the bound-factor constraints associated with $x_i^2$:
\begin{align*}
[(x_{i} - l_{i})^{2}]_{L} \ge 0 & \iff X_{ii} - 2l_{i}x_{i} + l_{i}^{2} \ge 0,\\
[(x_{i} - l_{i})(u_{i} - x_{i})]_{L} \ge 0 & \iff -X_{ii} + (l_{i} + u_{i})x_{i} - l_{i}u_{i} \ge 0, \\
[(u_{i} - x_{i})^{2}]_{L} \ge 0 & \iff X_{ii} - 2u_{i}x_{i} + u_{i}^{2} \ge 0.
\end{align*}
Therefore, every spurious variable $X_{ii}$ increases the size of $LP(\Omega)$ by one RLT variable and three bound-factor constraints at every node of the branch-and-bound tree.

\subsection{An illustrative example}
\label{subsec:motivating_example}

To illustrate how spurious variables arise, consider a polynomial optimization problem with $n=3$ variables and $\Omega = [0, 1]^{3}$, whose nonlinear monomials are
\begin{equation*}
x_{1}^{2}, \quad x_{2}^{2}, \quad x_{1}x_{2}, \quad \text{and} \quad x_{1}x_{3}.
\end{equation*}
All four nonlinear monomials are maximal, so the $J$-sets are $\{1, 1\}$, $\{2, 2\}$, $\{1, 2\}$, and $\{1, 3\}$. The $J$-set relaxation $LP(\Omega)$ thus contains only four RLT variables ($X_{11}$, $X_{22}$, $X_{12}$, and $X_{13}$) and $3 + 3 + 4 + 4 = 14$ bound-factor constraints.

Now, consider building the linearized moment matrices $M^L$ using $\omega^2$ for the bilinear $J$-sets:
\begin{itemize}
    \item For $J = \{1, 2\}$, the generating vector $\omega^{2} = (1, x_{1}, x_{2})^{T}$ yields
    \begin{equation*}
    M^{L} = \begin{pmatrix}
    1 & x_{1} & x_{2} \\
    x_{1} & X_{11} & X_{12} \\
    x_{2} & X_{12} & X_{22}
    \end{pmatrix}.
    \end{equation*}
    All RLT variables in this matrix ($X_{11}$, $X_{12}$, and $X_{22}$) are already present in $LP(\Omega)$, so any SDP cut derived from $M^L$ can be added without modifying the set of variables or bound-factor constraints.
    \item For $J = \{1, 3\}$, the generating vector $\omega^{2} = (1, x_{1}, x_{3})^{T}$ yields
    \begin{equation*}
    M^{L} = \begin{pmatrix}
    1 & x_{1} & x_{3} \\
    x_{1} & X_{11} & X_{13} \\
    x_{3} & X_{13} & X_{33}
    \end{pmatrix}.
    \end{equation*}
    While $X_{11}$ and $X_{13}$ belong to $LP(\Omega)$, the diagonal entry $X_{33} = [x_{3}^{2}]_{L}$ is a spurious variable because $x_3^2$ does not appear in the original problem. To generate SDP cuts from this matrix, the solver must introduce $X_{33}$ and its three bound-factor constraints into $LP(\Omega)$.
\end{itemize}

In dense instances, most quadratic terms $x_i^2$ are already present in the problem, so very few spurious variables are introduced. In contrast, structured real-world applications in MINLPLib, such as pooling, blending, water network, or multicommodity flow problems, are dominated by bilinear cross-products $x_i x_j$ with few or no univariate quadratic terms $x_i^2$. In such instances, the standard SDP cut procedure introduces a spurious diagonal variable $X_{ii}$ and three extra bound-factor constraints for almost every variable involved in a nonlinear term, increasing the size and solution time of the linear relaxations and, as we illustrate in our computational analysis, the presence of spurious variables may also increase the size of the branch-and-bound tree.

\section{Refined SDP cuts}
\label{sec:refined_sdp_cuts}

Motivated by the discussion in Section~\ref{sec:spurious_variables_diagnosis}, we propose a modified procedure for generating SDP cuts that strictly preserves the variable space of the $J$-set relaxation $LP(\Omega)$. Rather than expanding $LP(\Omega)$ with spurious diagonal variables and their bound-factor constraints, we restrict the construction of the generating vectors to variables whose quadratic RLT terms already exist in $LP(\Omega)$.

\subsection{Omitting spurious variables}
\label{subsec:refined_variables}

We define \(N^D\subseteq N\) as the set of indices $j$ for which $x_j^2$ appears in at least one problem monomial. Thus, the diagonal RLT variable $X_{jj}$ is present in the RLT relaxation $LP(\Omega)$. Given a $J$-set $J$, we define $J^D$ as the subset of variables present in $J$ that belong to $N^D$. Then, a generating vector $\omega$ associated with a $J$-set $J$ is said to be \emph{refined} if it only involves variables in $J^D$. Finally, any SDP cut derived from the resulting matrix $M^L = [\omega \omega^T]_L$ is called \emph{refined SDP cut}.

Restricting attention to variables in $N^D$ ensures, by construction, that adding a refined SDP cut $\alpha^{T} M^{L} \alpha \ge 0$ associated with $J$-set $J$ and refined vector $\omega^2_D := (1, (x_j)_{j \in J^D})^T$ requires introducing zero additional RLT variables and zero additional bound-factor constraints into $LP(\Omega)$:
\begin{itemize}
    \item By definition, for each $j \in J^D\subseteq N^D$, the diagonal RLT variable $X_{jj}$ is present in $LP(\Omega)$. Furthermore, for each pair of distinct indices $i, j \in J^D$, we have $\{i, j\} \subseteq J$, so the off-diagonal RLT variable $X_{ij}$ is also guaranteed to belong to $LP(\Omega)$.
    \item Now, consider matrix $M^L = [\omega^2_D(\omega^2_D)^{T}]_L$ and an associated valid cut $\alpha^{T} M^L \alpha \ge 0$. Then, combining the above point with the definition of $\omega^2_D$, we get that the cut only involves RLT variables already present in $LP(\Omega)$.
\end{itemize}

\subsection{Maximal refined vectors}
\label{subsec:maximal_subvector}

In sparse problems, a $J$-set $J$ may contain variables in both $N^D$ and $N\backslash N^D$. Disregarding an entire $J$-set whenever it contains a variable in $N\backslash N^D$ might prevent the generation of valid cuts involving the variables in $N^D$. Instead, as discussed above, for each $J$-set $J$, we extract the maximal subset of variables $J^D \subseteq J$ such that $J^D\subseteq N^D$ and build the corresponding refined vector $\omega^2_D$ (see Algorithm~\ref{alg:refined_vector}).

\begin{algorithm}[htbp]
\caption{Maximal Refined Subvector Generation for a $J$-set}
\label{alg:refined_vector}
\begin{algorithmic}[1]
\REQUIRE $J$-set $J$ with $|J| \ge 2$; $J$-set relaxation $LP(\Omega)$
\ENSURE Refined generating vector $\omega^2_D$, whenever $J\cap N^D\neq\emptyset$
\STATE Define set $J^D \leftarrow \{j \in J : X_{jj} \text{ is present in } LP(\Omega) \}$
\IF{$J^D\neq \emptyset$}
    \STATE Define $\omega^2_D \leftarrow (1, \; (x_{j})_{j \in J^D})^{T}$
    \RETURN $\omega^2_D$
\ELSE
    \RETURN $\emptyset$
\ENDIF
\end{algorithmic}
\end{algorithm}

Whenever every variable in $J$ belongs to $N^D$, this procedure recovers the standard $\omega^2$ generating vectors. If $J^D$ is a proper subset of $J$ (as in the $J$-set $J = \{1, 3\}$ of Section~\ref{subsec:motivating_example}), $M^L$ is restricted to the principal submatrix induced by $J^D$. Finally, if $J^D=\emptyset$, no matrix is constructed for $J$, avoiding the injection of spurious variables. Note that we may have $J$-sets $J\neq \bar J$ such that $J^D= \bar J^D$ and, whenever this happens, we retain a single copy of $\omega_D^2$.

Naturally, restricting the definition of $M^L$ to variables in $J^D$ may lose tightness. In the example of Section~\ref{subsec:motivating_example}, for $J=\{1,3\}$ the refined vector is $\omega_D^2=(1,x_1)^{T}$, so that $M^L = \begin{psmallmatrix}1 & x_1\\ x_1 & X_{11}\end{psmallmatrix}$ and the resulting cuts involve neither $x_3$ nor the bilinear variable $X_{13}$. This is consistent with the large reduction in the number of cuts per node reported in Section~\ref{sec:computational_experience}.

\subsection{Integration within RAPOSa}
\label{subsec:solver_integration}

We have integrated the refined SDP cuts procedure into the RLT-based solver RAPOSa \citep{GonzalezRodriguez2023}. Following the computational analysis of standard SDP cuts in \citet{GonzalezRodriguez2023}, we also reassessed several cut management alternatives in the context of refined cuts:
\begin{itemize}
    \item \textbf{Cut inheritance:} By default, cuts generated at a given node are inherited by all its descendant nodes in the branch-and-bound tree. Testing limited inheritance depths (such as inheriting cuts only to children or grandchildren) confirmed that full inheritance remains the best-performing strategy.
    \item \textbf{Cut generation rounds per node:} We tested running multiple cut-generation cycles (solving $LP(\Omega)$, adding refined SDP cuts, and re-solving $LP(\Omega)$ at the same node). Consistent with \citet{GonzalezRodriguez2023}, a single cut-generation pass per node provides the best balance between  tightness and node processing time.
    \item \textbf{Cut purging:} We also explored dynamically removing inherited cuts that have been inactive for a while in a given branch, but observed no performance gains over retaining all inherited cuts.
\end{itemize}
Therefore, our implementation of refined SDP cuts in RAPOSa applies Algorithm~\ref{alg:refined_vector} to each $J$-set, uses a $10 \times 10$ overlapping submatrix decomposition to compute negative eigenvalues, performs a single cut-generation pass per node, and inherits all generated cuts throughout the subtree.

\section{Computational experiments}
\label{sec:computational_experience}

For the numerical experiments reported in this paper, we use the global polynomial optimization solver RAPOSa~4.4.1 \citep{GonzalezRodriguez2023}, equipped with the mixed-integer extension developed in \citet{GonzalezDiaz2026}. Our computational study is conducted on six test sets derived from four well-known benchmark libraries:
\begin{itemize}
    \item \textbf{DS (continuous, 180 instances):} Taken from \citet{Dalkiran2016}, this set originally comprises 180 randomly generated continuous polynomial optimization problems of varying degrees, numbers of variables, and densities. Two of these instances are excluded from all the comparisons reported in this paper due to numerical failures, so the results refer to 178 instances (177 in Tables~\ref{tab:socp_gurobi_comparison} and~\ref{tab:socp_mosek_comparison}; see the footnote in Section~\ref{subsec:conic_experiments}).
    \item \textbf{BoxQP-spar (continuous, 99 instances):} A collection of 99 sparse box-constrained nonconvex quadratic programming instances derived from the classical BoxQP benchmark \citep{VandenbusscheNemhauser2005,BurerVandenbussche2009,Burer2010}.
    \item \textbf{MINLPLib (continuous, 187 instances; mixed-integer, 214 instances):} Extracted from MINLPLib \citep{Bussieck2003}, a reference library of mixed-integer nonlinear programming models arising in real-world applications. We selected all polynomial optimization instances with box-constrained variables, splitting them into 187 continuous instances and 214 mixed-integer instances.
    \item \textbf{QPLIB (continuous, 65 instances; mixed-integer, 141 instances):} Selected from the quadratic programming library QPLIB \citep{Furini2019} following the same criterion of finite box constraints, yielding 65 continuous instances and 141 mixed-integer instances.\footnote{RAPOSa can be downloaded from \url{https://raposa.usc.es/download/} and the benchmark instances used in this study are available at \url{https://raposa.usc.es/instances/}.}
\end{itemize}

All executions were performed on the Finisterrae~II supercomputer at the Galicia Supercomputing Centre (CESGA), using compute nodes equipped with two 24-core Intel Xeon Gold 6240R (Cascade Lake) CPUs, 192~GB of RAM, and 1~TB of SSD storage. Each instance was run with a time limit of 1~hour (3600~seconds), and the stopping criterion was set to a threshold of $0.001$ for either the relative or the absolute optimality gap.

To assess the performance of the different configurations under study, we report the following metrics across each test set:
\begin{itemize}
    \item \textbf{Unsolved:} Number of instances not solved to certified optimality within the 1-hour time limit.
    \item \textbf{Time:} Geometric mean of the running time (in seconds), excluding instances solved by all compared approaches in less than 5~seconds as well as instances not solved by any approach within the time limit.
    \item \textbf{Gap:} Geometric mean of the relative optimality gap upon termination, excluding instances solved by all compared approaches within the time limit and instances for which at least one approach failed to return a finite optimality gap.
    \item \textbf{L-Time:} Geometric mean of the computational time per node (in seconds) spent by the auxiliary linear/MILP/conic solver to solve the node relaxations, computed over the instances solved by all compared approaches within the time limit.
    \item \textbf{Nodes:} Geometric mean of the number of nodes explored in the branch-and-bound tree, computed over the instances solved by all compared approaches within the time limit.
    \item \textbf{Cuts:} Arithmetic mean of the number of SDP cuts added per node along the branch-and-bound tree across all instances in the test set.
\end{itemize}
In all summary tables, the number of instances included in the computation of each metric (after applying the corresponding exclusion rules) is indicated in parentheses next to the metric name. To facilitate comparisons, the first column (\texttt{Baseline}, corresponding to RAPOSa without SDP cuts and nonlinear conic constraints) reports absolute values for all metrics, whereas the subsequent columns report percentage variations relative to \texttt{Baseline} for \textbf{Time}, \textbf{Gap}, \textbf{L-Time}, and \textbf{Nodes}, and absolute values for \textbf{Unsolved} and \textbf{Cuts}.

\subsection{Isolating the performance drop. Impact of spurious variables}
\label{subsec:addvars_experiment}

To verify whether the performance degradation caused by standard SDP cuts is indeed driven by the introduction of spurious diagonal variables rather than by numerical issues associated with the cutting planes themselves, we first consider an isolated configuration termed \texttt{AddVars}:
\begin{itemize}
    \item For each $J$-set $J$, we identify all participating variables $x_i$ ($i \in J$).
    \item Whenever the diagonal RLT variable $X_{ii} = [x_i^2]_L$ is not present in the base $J$-set relaxation, we explicitly add $X_{ii}$ and its three degree-2 bound-factor constraints to the relaxation, exactly as the standard SDP cut procedure does.
    \item No SDP cuts are generated or added to the relaxation.
\end{itemize}

Table~\ref{tab:addvars_comparison} compares the default solver without SDP cuts (\texttt{Baseline}), the \texttt{AddVars} configuration, and the standard implementation of SDP cuts (\texttt{SDP cuts}) across all six test sets.

\begin{table}[htbp]
    \centering
    \footnotesize
    \setlength{\tabcolsep}{2.5pt} 
    \resizebox{\textwidth}{!}{%
    \begin{tabular}{llrrr | llrrr}
    \hline
    Test Set & Metric & Baseline & AddVars & SDP cuts & Test Set & Metric & Baseline & AddVars & SDP cuts \\
    \hline
    \textbf{DS}
    & Unsolved (178) & 19     & 19        & 9         & \textbf{BoxQP-spar}
    & Unsolved (99)  & 72     & 73        & 71        \\
    (continuous)
    & Time (109)     & 144.45 & $+6.82\%$ & $-31.01\%$ & (continuous)
    & Time (24)      & 244.14 & $+0.86\%$ & $-15.54\%$ \\
    & Gap (19)       & 0.0090 & $-0.06\%$ & $-54.82\%$ &
    & Gap (73)       & 0.3886 & $+2.12\%$ & $-5.06\%$  \\
    & L-Time (159)   & 0.59   & $-0.00\%$ & $-12.37\%$ &
    & L-Time (26)    & 0.010  & $+3.18\%$ & $+77.45\%$ \\
    & Nodes (159)    & 118.78 & $+9.02\%$ & $-30.72\%$ &
    & Nodes (26)     & 4417.97& $-2.45\%$ & $-45.13\%$ \\
    & Cuts (178)     & 0.00   & 0.00      & 777.82    &
    & Cuts (99)      & 0.00   & 0.00      & 1891.51   \\
    \hline
    \textbf{MINLPLib}
    & Unsolved (187) & 54     & 61          & 61          & \textbf{MINLPLib}
    & Unsolved (214) & 65     & 67          & 59          \\
    (continuous)
    & Time (43)      & 44.66  & $+114.40\%$ & $+106.81\%$ & (mixed-int.)
    & Time (93)      & 164.63 & $+11.75\%$  & $-19.59\%$  \\
    & Gap (46)       & 0.0963 & $+151.96\%$ & $+116.23\%$ &
    & Gap (62)       & 0.2739 & $+10.18\%$  & $-50.02\%$  \\
    & L-Time (125)   & 0.0019 & $+8.36\%$   & $+31.48\%$  &
    & L-Time (143)   & 92.63  & $-5.18\%$   & $-0.20\%$   \\
    & Nodes (125)    & 39.83  & $+27.89\%$  & $+37.41\%$  &
    & Nodes (143)    & 6.10   & $+6.96\%$   & $-22.02\%$  \\
    & Cuts (187)     & 0.00   & 0.00        & 1689.15     &
    & Cuts (214)     & 0.00   & 0.00        & 511.71      \\
    \hline
    \textbf{QPLIB}
    & Unsolved (65)  & 60     & 62         & 60         & \textbf{QPLIB}
    & Unsolved (141) & 61     & 63         & 63         \\
    (continuous)
    & Time (7)       & 406.60 & $+43.05\%$ & $+1.45\%$  & (mixed-int.)
    & Time (83)      & 285.26 & $+0.53\%$  & $+4.66\%$  \\
    & Gap (57)       & 0.1718 & $+30.20\%$ & $+18.24\%$ &
    & Gap (59)       & 2.3664 & $+17.10\%$ & $-2.34\%$  \\
    & L-Time (3)     & 0.0119 & $+6.03\%$  & $+21.68\%$ &
    & L-Time (76)    & 290.87 & $+7.67\%$  & $+0.13\%$  \\
    & Nodes (3)      & 617.70 & $+3.16\%$  & $-12.53\%$ &
    & Nodes (76)     & 1.25   & $-2.32\%$  & $-1.09\%$  \\
    & Cuts (65)      & 0.00   & 0.00       & 3967.56    &
    & Cuts (141)     & 0.00   & 0.00       & 704.33     \\
    \hline
    \end{tabular}
    }
    \caption{Comparison of Baseline, Additional Variables (AddVars), and standard SDP Cuts.}
    \label{tab:addvars_comparison}
\end{table}

The results in Table~\ref{tab:addvars_comparison} provide clear insights into how spurious variables affect performance across the different test sets:
\begin{enumerate}
    \item In the continuous MINLPLib test set, which consists primarily of sparse instances from real-world applications, simply introducing the spurious diagonal variables and their bound-factor constraints (\texttt{AddVars}) without adding a single SDP cut triggers a severe performance drop: the number of unsolved instances increases from 54 to 61, running time increases by $+114.40\%$, and the optimality gap worsens by $+151.96\%$. Remarkably, this degradation closely mirrors that of \texttt{SDP cuts} (61 unsolved instances, $+106.81\%$ in Time, and $+116.23\%$ in Gap). Note also that adding these uninvolved variables alters the bound-tightening and branching trajectories enough to increase the number of explored nodes by $+27.89\%$ in \texttt{AddVars}. Note, however, that the per-node relaxation time (L-Time) increases by only $8.36\%$ in \texttt{AddVars}, so a substantial part of the degradation seems to be associated with the larger number of explored nodes ($+27.89\%$) rather than with the cost per node alone. This indicates that the performance collapse observed on MINLPLib in \citet{GonzalezRodriguez2023} is mainly caused by the artificial expansion of the relaxation with spurious diagonal variables.

    \item A similar effect is observed in continuous QPLIB, where \texttt{AddVars} increases running time by $+43.05\%$, inflates the optimality gap by $+30.20\%$, and leaves 2 additional instances unsolved (62 vs.\ 60). Although the tightening provided by \texttt{SDP cuts} reduces the number of nodes by $-12.53\%$ and recovers those 2 instances, it is still insufficient to overcome the overhead of the expanded relaxation, ending with worse Time ($+1.45\%$) and Gap ($+18.24\%$) than \texttt{Baseline}. In BoxQP-spar, the overhead of \texttt{AddVars} is milder ($+0.86\%$ in Time, $+2.12\%$ in Gap, and 1 additional unsolved instance), allowing \texttt{SDP cuts} to achieve net improvements in Nodes ($-45.13\%$), Time ($-15.54\%$), and Gap ($-5.06\%$), despite a $+77.45\%$ increase in node relaxation time (L-Time).

    \item In the DS test set, where instances are randomly generated and contain most univariate quadratic terms $x_i^2$, very few spurious variables are added in \texttt{AddVars}, resulting in a modest overhead ($+6.82\%$ in Time, $+9.02\%$ in Nodes, and unchanged Unsolved and Gap). Consequently, \texttt{SDP cuts} perform very well on DS, reducing the number of unsolved instances from 19 to 9, running time by $-31.01\%$, and the optimality gap by $-54.82\%$.

    \item In the mixed-integer test sets, \texttt{AddVars} again degrades performance across both libraries. In mixed-integer MINLPLib, \texttt{AddVars} increases unsolved instances from 65 to 67, running time by $+11.75\%$, and gap by $+10.18\%$; when \texttt{SDP cuts} are activated, the added tightness is strong enough to solve 6 more instances than \texttt{Baseline} (59 vs.\ 65 unsolved) and reduce the gap by $-50.02\%$, but performance is still held back by the spurious variables. In mixed-integer QPLIB, \texttt{AddVars} loses 2 instances (63 vs.\ 61 unsolved) and widens the gap by $+17.10\%$, while \texttt{SDP cuts} also end with 63 unsolved instances and a $+4.66\%$ increase in running time.
\end{enumerate}

These results quantify the ``price'' of adding spurious variables. As shown by \citet{Gunluk2026}, diagonal terms are necessary to recover the full SDP tightness with sparse cuts. However, the results with \texttt{AddVars} show that, when these terms are spurious, their mere presence in the relaxation, together with their bound-factor constraints, degrades the performance of the solver in most test sets, even before a single SDP cut is added. Consistently with this explanation, standard SDP cuts offer their best performance in those test sets with smaller proportions of spurious variables, namely DS and BoxQP-spar, for which \texttt{AddVars} has a small impact on performance and the SDP cuts are very effective at reducing the size of the branch-and-bound tree.

To quantify these proportions, for each instance we compute the fraction of variables with a \emph{native} diagonal RLT variable, $\rho = |N^D|/|N|$, where $N^D$ is the set of indices $i$ such that $x_i$ appears with degree at least two in some monomial of $PP(\Omega)$ (Section~\ref{subsec:refined_variables}), so that $X_{ii}$ already belongs to $LP(\Omega)$. The complementary fraction $1-\rho$ is the proportion of variables whose diagonal RLT variable $X_{ii}$ would be spurious. Since variables appearing only in linear terms do not belong to any $J$-set and, hence, never give rise to spurious variables, we also report the same statistics with $\rho = |N^D|/|N^{NL}|$, where $N^{NL} \subseteq N$ denotes the set of variables appearing in at least one monomial of degree greater than one. In the mixed-integer test sets, integer and binary variables are counted like any other variable. Table~\ref{tab:diagonal_proportions} reports, for each test set, the mean and median of $\rho$ and $1-\rho$ across instances, together with the fraction of instances in which all variables have a native diagonal ($\rho = 1$), none of them does ($\rho = 0$, \emph{i.e.}, $N^D = \emptyset$), and at most half of them do ($\rho \leq 0.5$).

The differences between test sets are clear. In DS, the median proportion of spurious variables is 0 and $58.9\%$ of the instances contain no spurious variable, whereas in MINLPLib and QPLIB the median is 1 or very close to 1: between $49.3\%$ and $68.1\%$ of their instances have $N^D=\emptyset$, so that every variable involved in a $J$-set yields a spurious variable when standard SDP cuts are used. BoxQP-spar lies in between, with a mean proportion of spurious variables of $0.425$ and no instance with $N^D = \emptyset$. Restricting the computation to the variables in $N^{NL}$ does not change this picture. Instances in DS and BoxQP-spar were generated with varying overall densities (and, in DS, varying degrees), which results in different proportions of spurious variables: these range from 0 in the densest instances to values comparable to those of MINLPLib and QPLIB in the sparsest ones (above $0.8$ in the BoxQP-spar instances with a nominal density of $20\%$, and equal to 1 in the sparsest degree-2 DS instances). It is therefore the large share of dense instances that makes these two test sets favorable for standard SDP cuts. These numerical results are also consistent with those reported in \citet{Gunluk2026}, with their approach proving particularly effective in dense instances.

\begin{table}[htbp]
\centering
\footnotesize
\begin{tabular}{lrrrrrrrr}
\toprule
& & \multicolumn{4}{c}{Proportion of diagonal variables}
  & \multicolumn{3}{c}{Proportion of instances} \\
\cmidrule(lr){3-6} \cmidrule(lr){7-9}
& & \multicolumn{2}{c}{Native}
  & \multicolumn{2}{c}{Spurious} & & & \\
\cmidrule(lr){3-4} \cmidrule(lr){5-6}
Test set & Inst. & Mean & Median & Mean & Median
& $\rho=1$ & $\rho=0$ & $\rho\leq 0.5$ \\
\midrule
\multicolumn{9}{l}{\emph{(a) Relative to all variables: $\rho=|N^D|/|N|$}} \\
DS (cont.)            & 180 & 0.758 & 1.000 & 0.242 & 0.000 & 0.589 & 0.044 & 0.233 \\
BoxQP-spar (cont.)    &  99 & 0.575 & 0.560 & 0.425 & 0.440 & 0.051 & 0.000 & 0.444 \\
MINLPLib (cont.)      & 187 & 0.288 & 0.000 & 0.712 & 1.000 & 0.150 & 0.567 & 0.690 \\
MINLPLib (mixed-int.) & 214 & 0.221 & 0.000 & 0.779 & 1.000 & 0.159 & 0.626 & 0.813 \\
QPLIB (cont.)         &  67 & 0.389 & 0.002 & 0.611 & 0.998 & 0.313 & 0.493 & 0.612 \\
QPLIB (mixed-int.)    & 141 & 0.308 & 0.000 & 0.692 & 1.000 & 0.128 & 0.681 & 0.688 \\
\midrule
\multicolumn{9}{l}{\emph{(b) Relative to variables in nonlinear terms: $\rho=|N^D|/|N^{NL}|$}} \\
DS (cont.)            & 180 & 0.767 & 1.000 & 0.233 & 0.000 & 0.600 & 0.044 & 0.228 \\
BoxQP-spar (cont.)    &  99 & 0.575 & 0.560 & 0.425 & 0.440 & 0.051 & 0.000 & 0.444 \\
MINLPLib (cont.)      & 187 & 0.323 & 0.000 & 0.677 & 1.000 & 0.171 & 0.567 & 0.674 \\
MINLPLib (mixed-int.) & 214 & 0.346 & 0.000 & 0.654 & 1.000 & 0.327 & 0.626 & 0.668 \\
QPLIB (cont.)         &  67 & 0.426 & 0.002 & 0.574 & 0.998 & 0.403 & 0.493 & 0.582 \\
QPLIB (mixed-int.)    & 141 & 0.313 & 0.000 & 0.687 & 1.000 & 0.305 & 0.681 & 0.688 \\
\bottomrule
\end{tabular}
\caption{Proportions of native ($\rho$) and spurious ($1-\rho$) diagonal variables per instance in each test set, computed with respect to all variables (a) and to the variables appearing in nonlinear terms (b). The last three columns report the fraction of instances with $\rho = 1$, $\rho = 0$, and $\rho \leq 0.5$.}
\label{tab:diagonal_proportions}
\end{table}

\subsection{Performance of the refined SDP cuts}
\label{subsec:refined_sdp_experiment}

Having established that spurious diagonal variables are responsible for the degradation of standard SDP cuts on sparse benchmarks, we now evaluate the proposed \texttt{refined SDP cuts} (via Algorithm~\ref{alg:refined_vector}). Table~\ref{tab:refined_sdp_comparison} compares \texttt{Baseline}, standard \texttt{SDP cuts}, and \texttt{Refined SDP cuts} across the six test sets. Since the exclusion rules for Time, Gap, L-Time and Nodes depend on the set of configurations being compared, the \texttt{Baseline} values and the figures of standard \texttt{SDP cuts} in this table may differ slightly from those in Table~\ref{tab:addvars_comparison}.

\begin{table}[htbp]
    \centering
    \footnotesize
    \setlength{\tabcolsep}{2.5pt} 
    \resizebox{\textwidth}{!}{%
    \begin{tabular}{llrrr | llrrr}
    \hline
    Test Set & Metric & Baseline & SDP cuts & Ref. SDP cuts & Test Set & Metric & Baseline & SDP cuts & Ref. SDP cuts \\
    \hline
    \textbf{DS}
    & Unsolved (178) & 19     & 9           & 9           & \textbf{BoxQP-spar}
    & Unsolved (99)  & 72     & 71          & 70          \\
    (continuous)
    & Time (108)     & 152.05 & $-31.80\%$  & $-35.47\%$  & (continuous)
    & Time (24)      & 244.14 & $-15.54\%$  & $-26.24\%$  \\
    & Gap (19)       & 0.0090 & $-54.82\%$  & $-55.26\%$  &
    & Gap (73)       & 0.3886 & $-5.06\%$   & $-10.47\%$  \\
    & L-Time (159)   & 0.59   & $-12.37\%$  & $-12.37\%$  &
    & L-Time (26)    & 0.010  & $+77.45\%$  & $+45.10\%$  \\
    & Nodes (159)    & 118.78 & $-30.72\%$  & $-34.00\%$  &
    & Nodes (26)     & 4417.97& $-45.13\%$  & $-42.68\%$  \\
    & Cuts (178)     & 0.00   & 777.82      & 756.36      &
    & Cuts (99)      & 0.00   & 1891.51     & 948.75      \\
    \hline
    \textbf{MINLPLib}
    & Unsolved (187) & 54     & 61          & 53          & \textbf{MINLPLib}
    & Unsolved (214) & 65     & 59          & 54          \\
    (continuous)
    & Time (42)      & 40.23  & $+110.42\%$ & $-22.16\%$  & (mixed-int.)
    & Time (91)      & 153.84 & $-19.97\%$  & $-37.58\%$  \\
    & Gap (46)       & 0.0963 & $+116.23\%$ & $-20.61\%$  &
    & Gap (61)       & 0.3003 & $-50.59\%$  & $-64.52\%$  \\
    & L-Time (125)   & 0.0019 & $+31.48\%$  & $+1.83\%$   &
    & L-Time (144)   & 107.54 & $-0.26\%$   & $-0.48\%$   \\
    & Nodes (125)    & 39.83  & $+37.41\%$  & $-4.83\%$   &
    & Nodes (144)    & 6.02   & $-21.89\%$  & $-29.13\%$  \\
    & Cuts (187)     & 0.00   & 1689.15     & 34.86       &
    & Cuts (214)     & 0.00   & 511.71      & 137.32      \\
    \hline
    \textbf{QPLIB}
    & Unsolved (65)  & 60     & 60          & 58          & \textbf{QPLIB}
    & Unsolved (141) & 61     & 63          & 60          \\
    (continuous)
    & Time (7)       & 406.60 & $+1.45\%$   & $-27.24\%$  & (mixed-int.)
    & Time (81)      & 267.95 & $+4.78\%$   & $-1.71\%$   \\
    & Gap (57)       & 0.1718 & $+18.24\%$  & $-14.47\%$  &
    & Gap (58)       & 2.7056 & $-2.38\%$   & $-17.12\%$  \\
    & L-Time (3)     & 0.0119 & $+21.68\%$  & $-0.67\%$   &
    & L-Time (77)    & 317.39 & $+0.16\%$   & $+0.10\%$   \\
    & Nodes (3)      & 617.70 & $-12.53\%$  & $0.00\%$    &
    & Nodes (77)     & 1.24   & $-1.07\%$   & $0.00\%$    \\
    & Cuts (65)      & 0.00   & 3967.56     & 2301.41     &
    & Cuts (141)     & 0.00   & 704.33      & 27.71       \\
    \hline
    \end{tabular}
    }
    \caption{Comparison of Baseline, standard SDP Cuts, and Refined SDP Cuts.}
    \label{tab:refined_sdp_comparison}
\end{table}

The results in Table~\ref{tab:refined_sdp_comparison} show that restricting SDP cuts to variables in $N^D$ completely reverses the performance drops in sparse instances while further improving the gains in denser problems:
\begin{enumerate}
    \item The most striking improvement takes place in continuous MINLPLib. Because pure quadratic terms are relatively scarce in these instances, the refined strategy reduces the average number of added cuts per node from $1689.15$ to $34.86$, avoiding the introduction of spurious variables altogether. As a result, the $+31.48\%$ penalty in L-Time observed under standard \texttt{SDP cuts} virtually disappears ($+1.83\%$). Instead of losing 7 instances and more than doubling the running time ($+110.42\%$) and optimality gap ($+116.23\%$), \texttt{Refined SDP cuts} improve upon \texttt{Baseline} in the number of unsolved instances (53 vs.\ 54), running time ($-22.16\%$), optimality gap ($-20.61\%$) and explored nodes ($-4.83\%$), while remaining on par with it in per-node relaxation time (L-Time).

    \item A similar recovery is achieved in continuous QPLIB and BoxQP-spar. In continuous QPLIB, when using only variables in $N^D$, the average number of cuts per node reduces from $3967.56$ to $2301.41$ and eliminates the $+21.68\%$ overhead in {L-Time} ($-0.67\%$). Consequently, \texttt{Refined SDP cuts} solve 2 more instances than both \texttt{Baseline} and standard \texttt{SDP cuts} (58 vs.\ 60 unsolved), turning the previous runtime ($+1.45\%$) and gap ($+18.24\%$) degradations into net reductions of $-27.24\%$ and $-14.47\%$, respectively. In {BoxQP-spar}, halving the average number of cuts per node ($948.75$ vs.\ $1891.51$) reduces the {L-Time} overhead from $+77.45\%$ to $+45.10\%$. Although \texttt{Refined SDP cuts} explore a slightly higher number of nodes than the unrefined version ($-42.68\%$ vs.\ $-45.13\%$), the faster node processing yields 1 fewer unsolved instance (70 vs.\ 71), a larger runtime reduction ($-26.24\%$ vs.\ $-15.54\%$), and more than double the optimality gap reduction ($-10.47\%$ vs.\ $-5.06\%$).

    \item In the DS test set, where most variables belong to $N^D$ due to the higher density of the polynomials, the average number of cuts per node decreases only slightly (from $777.82$ to $756.36$). Nevertheless, discarding the few remaining spurious variables still yields measurable improvements over standard \texttt{SDP cuts}: \texttt{Refined SDP cuts} preserve the reduction of 10 unsolved instances (from 19 to 9) while further improving running time ($-35.47\%$ vs.\ $-31.80\%$), optimality gap ($-55.26\%$ vs.\ $-54.82\%$), and explored nodes ($-34.00\%$ vs.\ $-30.72\%$).

    \item The benefits of the refined strategy extend consistently to mixed-integer problems. In mixed-integer MINLPLib, generating fewer but refined cuts ($137.32$ vs.\ $511.71$ per node) substantially amplifies the gains of standard \texttt{SDP cuts}: unsolved instances drop from 65 (\texttt{Baseline}) and 59 (\texttt{SDP cuts}) to 54, total running time decreases by $-37.58\%$ (nearly doubling the $-19.97\%$ improvement of standard cuts), the optimality gap is reduced by $-64.52\%$ (vs.\ $-50.59\%$), and explored nodes fall by $-29.13\%$ (vs.\ $-21.89\%$). Likewise, in mixed-integer QPLIB, where unrefined cuts degraded performance (increasing unsolved instances from 61 to 63 and running time by $+4.78\%$), the selective addition of $27.71$ refined cuts per node solves 1 more instance than \texttt{Baseline} (60 vs.\ 61 unsolved), reduces running time by $-1.71\%$, and narrows the optimality gap by $-17.12\%$ (compared to $-2.38\%$ under standard cuts).
\end{enumerate}

In summary, \texttt{Refined SDP cuts} significantly improve upon \texttt{Baseline} and standard \texttt{SDP cuts} across all six continuous and mixed-integer benchmark suites in terms of running time and optimality gap, making them suitable for inclusion as the default strategy on RLT-based global solvers.

\section{Refined strategies for conic tightenings}
\label{sec:conic_generalization}

An important implication of the analysis in Sections~\ref{sec:spurious_variables_diagnosis} and~\ref{sec:refined_sdp_cuts} is that the appearance of spurious diagonal variables is not specific to linear SDP cuts, but affects any matrix-based conic tightening of $J$-set RLT relaxations. In this section, we show that direct Second-Order Cone Programming (SOCP) and Semidefinite Programming (SDP) tightenings \citep[recently studied in the context of RAPOSa in][]{GonzalezRodriguez2025} suffer from the exact same structural overhead, and we evaluate the impact of extending our refinement rule to these nonlinear conic formulations.

\subsection{Spurious variables in SOCP and SDP tightenings}
\label{subsec:conic_spurious_vars}

Rather than approximating positive semidefiniteness through linear outer-approximation cuts, \citet{GonzalezRodriguez2025} explored tightening the node relaxations $LP(\Omega)$ by directly adding nonlinear conic constraints and solving the resulting subproblems with specialized conic solvers:
\begin{enumerate}
    \item \textbf{Direct SDP tightenings:} For each $J$-set $J$, using the generating vector $\omega^{2} = (1, (x_{j})_{j \in J})^{T}$ (referred to as Approach~2 in \citealp{GonzalezRodriguez2025}), the linear matrix inequality $M^{L} = [\omega^{2}(\omega^{2})^{T}]_{L} \succeq 0$ is imposed directly on the node relaxation.
    \item \textbf{Direct SOCP tightenings:} For each $J$-set $J$ and each pair of distinct variables $x_{i}, x_{j} \in J$ ($i \ne j$), positive semidefiniteness of the $2 \times 2$ principal submatrix $\begin{psmallmatrix} X_{ii} & X_{ij} \\ X_{ij} & X_{jj} \end{psmallmatrix} \succeq 0$ is imposed via the rotated second-order cone constraint:
    \begin{equation}
    \label{eq:socp_cone}
    X_{ii} X_{jj} \ge X_{ij}^{2}, \; X_{ii} \ge 0, \; X_{jj} \ge 0 \iff \frac{X_{ii} + X_{jj}}{2} \ge \left\| \begin{pmatrix} X_{ij} \\ \frac{X_{ii} - X_{jj}}{2} \end{pmatrix} \right\|_{2},
    \end{equation}
    complemented, whenever a variable $x_i$ appears with multiplicity at least two in $J$, by the univariate second-order cone constraint $X_{ii} \ge x_{i}^{2} \iff \frac{1 + X_{ii}}{2} \ge \left\| \begin{psmallmatrix} x_{i} \\ \frac{1 - X_{ii}}{2} \end{psmallmatrix} \right\|_{2}$.
\end{enumerate}

Notice that both conic formulations require the explicit presence of the diagonal RLT variables $X_{ii}$: the direct SDP constraint $M^L \succeq 0$ includes $M^L_{ii} = X_{ii}$ for every $i \in J$, and the SOCP constraint~\eqref{eq:socp_cone} involves both $X_{ii}$ and $X_{jj}$ for every bilinear pair $i, j \in J$. Consequently, in sparse problems, standard implementations of direct SOCP and SDP tightenings introduce the exact same spurious diagonal variables $X_{ii}$ and degree-2 bound-factor constraints analyzed in Section~\ref{sec:spurious_variables_diagnosis}. In the conic setting, this dimensional expansion is even more costly than in LP relaxations, because interior-point algorithms in conic solvers scale less favorably with the number of variables and conic constraints.

Applying our refinement principle to both conic families is straightforward:
\begin{itemize}
    \item \textbf{Refined SDP tightenings:} For each $J$-set $J$, the linear matrix inequality $M^L \succeq 0$ is defined using the refined generating vector $\omega_D$ returned by Algorithm~\ref{alg:refined_vector}.
    \item \textbf{Refined SOCP tightenings:} For each $J$-set $J$, the second-order cone constraint~\eqref{eq:socp_cone} is added for a pair of distinct variables $x_i, x_j \in J$ if and only if \emph{both} $x_i$ and $x_j$ belong to $N^D$ (\emph{i.e.}, both $X_{ii}$ and $X_{jj}$ already belong to $LP(\Omega)$). Note that the univariate constraint $\frac{1 + X_{ii}}{2} \ge \left\| \begin{psmallmatrix} x_{i} \\ \frac{1 - X_{ii}}{2} \end{psmallmatrix} \right\|_{2}$ is only defined when $x_i$ has multiplicity at least two in $J$, in which case, by definition, $x_i$ belongs to $N^D$.
\end{itemize}

\subsection{Computational evaluation across conic solvers}
\label{subsec:conic_experiments}

Following \citet{GonzalezRodriguez2025}, we evaluate the standard and refined versions of direct SOCP tightenings using both Gurobi \citep{Gurobi} and Mosek \citep{Mosek} as auxiliary conic solvers, and direct SDP tightenings using Mosek. 
Tables~\ref{tab:socp_gurobi_comparison}, \ref{tab:socp_mosek_comparison}, and~\ref{tab:sdp_mosek_comparison} report the results for SOCP with Gurobi, SOCP with Mosek, and SDP with Mosek, respectively.
\footnote{Because Mosek does not support mixed-integer semidefinite subproblems in the same manner as MILP or MISOCP relaxations, Table~\ref{tab:sdp_mosek_comparison} is restricted to the four continuous test sets. Also note that in Tables~\ref{tab:socp_gurobi_comparison}--\ref{tab:sdp_mosek_comparison}, a small number of instances that caused numerical failures in the auxiliary conic solvers were excluded from the respective comparisons (between 0 and 9 per test set with respect to the full test sets described in Section~\ref{sec:computational_experience}, as can be read from the number of instances shown next to Unsolved in each table).}

\begin{table}[!htbp]
    \centering
    \footnotesize
    \setlength{\tabcolsep}{2.5pt} 
    \resizebox{\textwidth}{!}{%
    \begin{tabular}{llrrr | llrrr}
    \hline
    Test Set & Metric & Baseline & SOCP Gurobi & Ref. SOCP Gurobi & Test Set & Metric & Baseline & SOCP Gurobi & Ref. SOCP Gurobi \\
    \hline
    \textbf{DS}      & Unsolved (177)  & 19       & 51          & 51          & \textbf{BoxQP-spar} & Unsolved (99)   & 72       & 81          & 79 \\
    (continuous)     & Time (116)      & 57.14    & $+537.87\%$ & $+500.70\%$ & (continuous)     & Time (27)       & 83.25    & $+357.23\%$ & $+262.24\%$ \\
                     & Gap (52)        & 0.0022   & $+1118.67\%$& $+1035.55\%$&                  & Gap (81)        & 0.2157   & $+104.13\%$ & $+84.56\%$ \\
                     & L-Time (125)    & 0.44     & $+844.15\%$ & $+838.64\%$ &                  & L-Time (18)     & 0.009    & $+2014.17\%$& $+1362.66\%$ \\
                     & Nodes (125)     & 82.63    & $-5.26\%$   & $-11.99\%$  &                  & Nodes (18)      & 1311.53  & $-51.43\%$  & $-47.31\%$ \\
    \hline
    \textbf{MINLPLib} & Unsolved (178)  & 48       & 63          & 55          & \textbf{MINLPLib} & Unsolved (209)  & 62       & 91          & 56 \\
    (continuous)     & Time (54)       & 22.13    & $+595.55\%$ & $+157.74\%$ & (mixed-int.)     & Time (101)      & 70.13    & $+470.81\%$ & $-7.51\%$ \\
                     & Gap (50)        & 0.0343   & $+461.45\%$ & $+152.67\%$ &                  & Gap (90)        & 0.0423   & $+695.41\%$ & $-28.78\%$ \\
                     & L-Time (112)    & 0.0018   & $+2212.72\%$& $+572.32\%$ &                  & L-Time (111)    & 10.12    & $+943.69\%$ & $+209.48\%$ \\
                     & Nodes (112)     & 22.22    & $+41.57\%$  & $+2.63\%$   &                  & Nodes (111)     & 6.24     & $-40.22\%$  & $-50.06\%$ \\
    \hline
    \textbf{QPLIB}   & Unsolved (57)   & 53     & 52          & 50          & \textbf{QPLIB}   & Unsolved (141)  & 61       & 105         & 71 \\
    (continuous)     & Time (7)        & 497.12   & $+356.92\%$ & $-33.36\%$  & (mixed-int.)     & Time (80)       & 259.39   & $+565.06\%$ & $+50.43\%$ \\
                     & Gap (50)        & 0.1647   & $+2.83\%$   & $-14.57\%$  &                  & Gap (98)        & 0.1075   & $+2032.32\%$& $+132.13\%$ \\
                     & L-Time (2)      & 0.0162   & $+410.32\%$ & $+6.56\%$   &                  & L-Time (36)     & 114.47   & $+587.16\%$ & $+231.61\%$ \\
                     & Nodes (2)       & 33917.09 & $-13.47\%$  & $0.00\%$    &                  & Nodes (36)      & 1.00     & $0.00\%$    & $0.00\%$ \\
    \hline
    \end{tabular}
    }
    \caption{Comparison of Baseline, SOCP Gurobi, and Refined SOCP Gurobi.}
    \label{tab:socp_gurobi_comparison}
\end{table}

\begin{table}[!htbp]
    \centering
    \footnotesize
    \setlength{\tabcolsep}{2.5pt} 
    \resizebox{\textwidth}{!}{%
    \begin{tabular}{llrrr | llrrr}
    \hline
    Test Set & Metric & Baseline & SOCP Mosek & Ref. SOCP Mosek & Test Set & Metric & Baseline & SOCP Mosek & Ref. SOCP Mosek \\
    \hline
    \textbf{DS}      & Unsolved (177)  & 19       & 31          & 32          & \textbf{BoxQP-spar} & Unsolved (99)   & 72       & 79          & 78 \\
    (continuous)     & Time (113)      & 63.43    & $+118.53\%$ & $+110.39\%$ & (continuous)     & Time (27)       & 83.25    & $+214.72\%$ & $+178.41\%$ \\
                     & Gap (33)        & 0.0035   & $+63.83\%$  & $+62.77\%$  &                  & Gap (79)        & 0.2471   & $+81.51\%$  & $+72.90\%$ \\
                     & L-Time (144)    & 0.62     & $+2.40\%$   & $+2.20\%$   &                  & L-Time (20)     & 0.009    & $+1129.56\%$& $+867.05\%$ \\
                     & Nodes (144)     & 108.84   & $-4.74\%$   & $-13.40\%$  &                  & Nodes (20)      & 1769.77  & $-49.40\%$  & $-46.49\%$ \\
    \hline
    \textbf{MINLPLib} & Unsolved (182)  & 53       & 61          & 58          & \textbf{MINLPLib} & Unsolved (212)  & 65       & 92          & 88 \\
    (continuous)     & Time (51)       & 26.07    & $+361.28\%$ & $+229.62\%$ & (mixed-int.)     & Time (81)       & 82.32    & $+357.47\%$ & $+186.83\%$ \\
                     & Gap (48)        & 0.0796   & $+69.39\%$  & $+66.49\%$  &                  & Gap (83)        & 0.0662   & $+576.75\%$ & $+404.06\%$ \\
                     & L-Time (118)    & 0.0019   & $+2741.34\%$& $+2354.32\%$&                  & L-Time (120)    & 8.59     & $+1035.63\%$& $+340.15\%$ \\
                     & Nodes (118)     & 31.59    & $+29.80\%$  & $+3.52\%$   &                  & Nodes (120)     & 10.20    & $+0.51\%$   & $+0.58\%$ \\
    \hline
    \textbf{QPLIB}   & Unsolved (65)   & 61       & 59          & 58  & \textbf{QPLIB}   & Unsolved (138)  & 61       & 110         & 108 \\
    (continuous)     & Time (7)        & 461.55   & $+44.84\%$  & $+1.97\%$   & (mixed-int.)     & Time (77)       & 250.00   & $+702.65\%$ & $+533.69\%$ \\
                     & Gap (56)        & 0.1759   & $-7.18\%$   & $-9.30\%$   &                  & Gap (106)       & 0.0802   & $+2427.50\%$& $+2084.63\%$ \\
                     & L-Time (3)      & 0.0119   & $+1083.04\%$& $+547.55\%$ &                  & L-Time (27)     & 114.38   & $+502.28\%$ & $+318.07\%$ \\
                     & Nodes (3)       & 617.70   & $-20.87\%$  & $+27.53\%$  &                  & Nodes (27)      & 3.12     & $0.00\%$    & $0.00\%$ \\
    \hline
    \end{tabular}
    }
    \caption{Comparison of Baseline, SOCP Mosek, and Refined SOCP Mosek.}
    \label{tab:socp_mosek_comparison}
\end{table}

\begin{table}[!htbp]
    \centering
    \footnotesize
    \setlength{\tabcolsep}{2.5pt} 
    \resizebox{\textwidth}{!}{%
    \begin{tabular}{llrrr | llrrr}
    \hline
    Test Set & Metric & Baseline & SDP Mosek & Ref. SDP Mosek & Test Set & Metric & Baseline & SDP Mosek & Ref. SDP Mosek \\
    \hline
    \textbf{DS}      & Unsolved (178)  & 19       & 29          & 29          & \textbf{BoxQP-spar} & Unsolved (99)   & 72       & 82          & 79 \\
    (continuous)     & Time (112)      & 70.10    & $+119.47\%$ & $+109.84\%$ & (continuous)     & Time (27)       & 83.25    & $+380.75\%$ & $+275.03\%$ \\
                     & Gap (30)        & 0.0040   & $+87.81\%$  & $+75.24\%$  &                  & Gap (82)        & 0.2020   & $+118.16\%$ & $+88.75\%$ \\
                     & L-Time (148)    & 0.62     & $+94.85\%$  & $+93.47\%$  &                  & L-Time (17)     & 0.009    & $+2234.71\%$& $+1533.30\%$ \\
                     & Nodes (148)     & 107.15   & $-39.95\%$  & $-38.56\%$  &                  & Nodes (17)      & 1068.49  & $-50.54\%$  & $-48.76\%$ \\
    \hline
    \textbf{MINLPLib} & Unsolved (182)  & 53       & 68          & 61          & \textbf{QPLIB}   & Unsolved (65)   & 61       & 61          & 58 \\
    (continuous)     & Time (55)       & 20.20    & $+652.97\%$ & $+357.99\%$ & (continuous)     & Time (8)        & 534.03   & $+95.77\%$  & $+20.01\%$ \\
                     & Gap (55)        & 0.0456   & $+346.08\%$ & $+126.33\%$ &                  & Gap (57)        & 0.1442   & $+23.48\%$  & $-7.92\%$ \\
                     & L-Time (111)    & 0.0019   & $+4254.61\%$& $+2634.94\%$&                  & L-Time (2)      & 0.0092   & $+3059.32\%$& $+859.49\%$ \\
                     & Nodes (111)     & 20.44    & $+23.89\%$  & $+4.28\%$   &                  & Nodes (2)       & 102.60   & $+53.58\%$  & $+62.62\%$ \\
    \hline
    \end{tabular}
    }
    \caption{Comparison of Baseline, SDP Mosek, and Refined SDP Mosek.}
    \label{tab:sdp_mosek_comparison}
\end{table}

A joint examination of Tables~\ref{tab:socp_gurobi_comparison}--\ref{tab:sdp_mosek_comparison} leads to several conclusions:
\begin{enumerate}
    \item First, consistent with the findings reported in \citet{GonzalezRodriguez2025}, solving nonlinear SOCP or SDP relaxations at every node of the branch-and-bound tree is, on aggregate, less competitive than solving LP or MILP relaxations (\texttt{Baseline}). Although the conic constraints substantially reduce the number of explored nodes in some test sets (BoxQP-spar with every conic formulation, DS with \texttt{SDP Mosek}, and mixed-integer MINLPLib with \texttt{SOCP Gurobi}), the computational cost per node (L-Time) is multiplied by a factor of roughly 5 to 45 in all cases except DS with Mosek (where it increases by $+2.40\%$ with SOCP and by $+94.85\%$ with SDP). This increase often outweighs the reduction in tree size when a single conic configuration is applied uniformly across all instances.
    \item Second, comparing \texttt{Refined SOCP Gurobi} against standard \texttt{SOCP Gurobi} in Table~\ref{tab:socp_gurobi_comparison} reveals that eliminating spurious diagonal variables reduces the running time, the optimality gap and the per-node solution time in every test set, with particularly large improvements in MINLPLib and QPLIB and modest ones in DS (where the number of unsolved instances does not change):
    \begin{itemize}
        \item In continuous {MINLPLib}, standard \texttt{SOCP Gurobi} increases the number of unsolved instances from 48 to 63, running time by $+595.55\%$, optimality gap by $+461.45\%$, and {L-Time} by $+2212.72\%$. With \texttt{Refined SOCP Gurobi}, 8 of those unsolved instances are recovered (55 unsolved), the {L-Time} overhead is reduced nearly fourfold (to $+572.32\%$), and the increases in Time and Gap drop to $+157.74\%$ and $+152.67\%$, respectively.
        \item In mixed-integer {MINLPLib}, the impact of the refined filtering is particularly remarkable: whereas standard \texttt{SOCP Gurobi} loses 29 instances relative to \texttt{Baseline} (91 vs.\ 62 unsolved), \texttt{Refined SOCP Gurobi} solves 35 more instances than standard \texttt{SOCP Gurobi} and 6 more than \texttt{Baseline} (56 unsolved), while outperforming \texttt{Baseline} in running time ($-7.51\%$), optimality gap ($-28.78\%$), and explored nodes ($-50.06\%$).
        \item In continuous {QPLIB}, \texttt{Refined SOCP Gurobi} turns the $+356.92\%$ and $+2.83\%$ runtime and gap increases of standard \texttt{SOCP Gurobi} into net improvements over \texttt{Baseline} of $-33.36\%$ in Time and $-14.57\%$ in Gap, solving 3 more instances than \texttt{Baseline} (50 vs.\ 53 unsolved) and reducing the {L-Time} overhead from $+410.32\%$ to just $+6.56\%$ (note that Time and L-Time are computed over only 7 and 2 instances, respectively, in this test set). In mixed-integer {QPLIB}, where standard \texttt{SOCP Gurobi} leaves 105 instances unsolved (vs.\ 61 in \texttt{Baseline}), \texttt{Refined SOCP Gurobi} recovers 34 solved instances (71 unsolved) and reduces the runtime and gap penalties by an order of magnitude.
        \item In {BoxQP-spar} and {DS}, \texttt{Refined SOCP Gurobi} also consistently improves upon standard \texttt{SOCP Gurobi} in both running time and optimality gap, solving 2 additional instances in {BoxQP-spar} (79 vs.\ 81 unsolved).
    \end{itemize}

    \item Third, the results for \texttt{SOCP Mosek} in Table~\ref{tab:socp_mosek_comparison} confirm that the benefits of the refined strategy are independent of the auxiliary conic solver. As noted in \citet{GonzalezRodriguez2025}, Mosek is noticeably faster than Gurobi on continuous SOCP tightenings in {DS} and {QPLIB}. Note that, in continuous QPLIB, Table~\ref{tab:socp_mosek_comparison} includes 65 instances, whereas Table~\ref{tab:socp_gurobi_comparison} only includes 57 of them, since the remaining 8 instances caused numerical failures with \texttt{SOCP Gurobi}; as none of these 8 instances is solved by \texttt{Baseline}, its number of unsolved instances is 61 in the former and 53 in the latter. When moving from standard \texttt{SOCP Mosek} to \texttt{Refined SOCP Mosek}, performance improves in every sparse benchmark (fewer unsolved instances and lower Time, Gap and L-Time): in continuous {MINLPLib}, unsolved instances decrease from 61 to 58 and the runtime increase drops from $+361.28\%$ to $+229.62\%$; in mixed-integer {MINLPLib}, unsolved instances drop from 92 to 88, {L-Time} overhead is cut by more than two-thirds ($+340.15\%$ vs.\ $+1035.63\%$), and the runtime increase is nearly halved ($+186.83\%$ vs.\ $+357.47\%$); and in continuous {QPLIB}, \texttt{Refined SOCP Mosek} solves 3 more instances than \texttt{Baseline} (58 vs.\ 61 unsolved), improves the optimality gap by $-9.30\%$, and nearly eliminates the runtime overhead ($+1.97\%$ vs.\ $+44.84\%$).

    \item Fourth, Table~\ref{tab:sdp_mosek_comparison} shows that the exact same pattern holds for direct semidefinite tightenings (\texttt{SDP Mosek}). In continuous {MINLPLib}, \texttt{Refined SDP Mosek} solves 7 more instances than standard \texttt{SDP Mosek} (61 vs.\ 68 unsolved), nearly halves the runtime penalty ($+357.99\%$ vs.\ $+652.97\%$), reduces the gap increase from $+346.08\%$ to $+126.33\%$, and cuts {L-Time} from $+4254.61\%$ to $+2634.94\%$. In continuous {QPLIB}, while standard \texttt{SDP Mosek} fails to improve the number of solved instances (61 unsolved) and worsens the optimality gap by $+23.48\%$, \texttt{Refined SDP Mosek} solves 3 more instances than \texttt{Baseline} (58 vs.\ 61 unsolved), achieves a net gap reduction of $-7.92\%$, and reduces the {L-Time} increase from $+3059.32\%$ down to $+859.49\%$. Improvements are likewise observed in {BoxQP-spar} (3 fewer unsolved instances and substantial reductions in Time, Gap, and L-Time) and {DS}.
\end{enumerate}

Overall, these experiments show that the refined filtering principle also applies to the conic enhancements of RLT relaxations. With respect to the corresponding standard conic tightenings, the refined versions yield lower running times and optimality gaps in all 16 test-set/configuration pairs, and fewer unsolved instances in 13 of them. These gains, however, are not enough to make conic tightenings competitive in general. Compared with \texttt{Baseline}, the refined conic tightenings have a lower running time only in mixed-integer MINLPLib and continuous QPLIB with \texttt{SOCP Gurobi}, and they solve more instances only in continuous QPLIB (with the three conic tightenings) and in mixed-integer MINLPLib (with \texttt{SOCP Gurobi}). Linear \texttt{Refined SDP cuts} (Table~\ref{tab:refined_sdp_comparison}) therefore remain the best stand-alone choice, due to the speed and warm-starting capabilities of LP and MILP solvers. However, as discussed in \citet{GonzalezRodriguez2025}, SOCP and SDP tightenings perform remarkably well on certain subclasses of problems, and their refined versions are expected to further enhance these benefits. Beyond this promising specialized use, refined conic tightenings may also provide valuable additional options for machine-learning-driven algorithm selection \citep{GonzalezRodriguez2025,GomezCasares2026}; see also \citealp{GomezCasaresASML2025} for a software package for algorithm selection.

\section{Conclusions and future research directions}
\label{sec:conclusions}

In this paper, we have investigated the performance degradation caused by linear semidefinite programming (SDP) cuts when integrated into state-of-the-art RLT-based global optimization solvers \citep{GonzalezRodriguez2023}. Although SDP cuts are designed to tighten RLT linear relaxations at a modest computational cost \citep{Sherali2012}, their standard construction from $J$-set generating vectors requires the presence of diagonal RLT variables $X_{ii} = [x_i^2]_L$ for every variable participating in a $J$-set.

Through structural analysis and an isolated computational experiment (\texttt{AddVars}), we showed that when these pure quadratic terms are absent from the original polynomial formulation, introducing the resulting \emph{spurious diagonal variables} and their associated degree-2 bound-factor constraints inflates the size of the linear relaxations and undermines the sparsity-preserving role of the $J$-sets. In continuous MINLPLib, the overhead of adding these spurious variables alone reproduces most of the observed slowdown and optimality gap deterioration; in continuous QPLIB it also degrades running time ($+43.05\%$) and gap ($+30.20\%$), although the standard SDP cuts partly compensate for it.

To overcome this bottleneck, we proposed the \emph{refined SDP cuts} strategy, which restricts the generating vector of each $J$-set to its maximal subset of variables, namely those whose quadratic RLT variables $X_{ii}$ are already present in the base $J$-set relaxation. This guarantees that all generated SDP cuts operate strictly within the existing variable space of the relaxation, requiring zero additional RLT variables and zero additional bound-factor constraints. Our computational study in RAPOSa across six continuous and mixed-integer test sets (DS, BoxQP-spar, MINLPLib, and QPLIB) demonstrated that:
\begin{itemize}
    \item On sparse continuous benchmarks (MINLPLib, QPLIB, and BoxQP-spar), \texttt{Refined SDP cuts} eliminate the performance degradation of standard SDP cuts, solving more instances than the baseline solver and achieving running time reductions of $22.2\%$ to $27.2\%$ alongside optimality gap reductions of $10.5\%$ to $20.6\%$.
    \item On dense continuous instances (DS), where most variables belong to $N^D$, \texttt{Refined SDP cuts} preserve the reduction of 10 unsolved instances achieved by standard SDP cuts while further improving running times ($-35.5\%$), optimality gaps ($-55.3\%$), and explored nodes ($-34.0\%$).
    \item On mixed-integer polynomial benchmarks (mixed-integer MINLPLib and QPLIB), \texttt{Refined SDP cuts} consistently outperform both the baseline and standard SDP cuts, solving 11 additional instances in mixed-integer MINLPLib with a $37.6\%$ reduction in running time and a $64.5\%$ reduction in optimality gap.
    \item When extended to direct nonlinear SOCP and SDP tightenings solved with Gurobi and Mosek, the refined strategy reduces the node relaxation time, the running time and the optimality gap with respect to the corresponding standard conic relaxations in every test set and conic configuration (and the number of unsolved instances in most of them). Nevertheless, the conic relaxations remain slower than the baseline in most test sets, so linear \texttt{Refined SDP cuts} remain the best stand-alone choice.
\end{itemize}

More broadly, our results complement the recent work of \citet{Gunluk2026} on sparse SDP cuts. Their framework, which always includes the whole diagonal of the lifted matrix, shows that sparse SDP cuts can attain the bound of the full SDP relaxation. Our computational study shows the other side of this trade-off: when the diagonal terms are not present in the original formulation, introducing them has a significant computational cost which, in RLT-based branch-and-bound for sparse problems, generally outweighs the additional tightness. Care should therefore be taken when adding SDP cuts that involve diagonal variables to sparse relaxations, weighing the potential tightening against the cost of the spurious variables and bound-factor constraints they require.

This work opens several avenues for future research. First, the concept of refined generating vectors can be naturally extended to higher-degree moment matrices, such as the vector $\omega^3$ in \citet{Sherali2012}, by requiring that any higher-order monomial included in the generating vector have its squared counterpart already present in the $J$-set relaxation. Second, selectively introducing $X_{ii}$ spurious variables when $x_i$ participates in a large number of bilinear terms $x_i x_j$, could offer an intermediate trade-off between full refinement and full expansion (for instance, adding them only at high-degree nodes in the variable intersection graph). The sparse PSD cut framework of \citet{Gunluk2026} could guide such decisions, for instance by estimating the bound improvement associated with including each diagonal entry in the sparsity pattern. Conversely, their projection-based separation procedure could be applied to the refined sparsity pattern, yielding the strongest SDP cuts that do not require spurious variables, including cuts that span several $J$-sets. 
Finally, embedding both refined SDP cuts and refined nonlinear SOCP/SDP relaxations into the machine learning algorithm-selection frameworks of \citet{Ghaddar2023}, \citet{GonzalezRodriguez2025}, and \citet{GomezCasares2026} is a promising direction to further improve the performance of global solvers for polynomial optimization.

\section*{Acknowledgments}
Supported through projects PID2025-170122NB-C31 and PID2025-170122NB-C33 funded by MICIU/AEI/10.13039/501100011033/ and by ERDF/EU. Supported by the Xunta de Galicia (Consellería de Educación, Ciencia, Universidades e FP) under the GRC grants ED431C 2024/26 and ED431C 2025/03. Brais González-Rodríguez acknowledges the support from MICIU, through grant BG23/00155.

\bibliographystyle{ecta}
\bibliography{references}

\end{document}